\documentclass[11pt, twosides]{amsart}
\usepackage{amsfonts}
\usepackage{indentfirst,amsthm,bm,amsmath}
\usepackage{hyperref}
\usepackage[pagewise]{lineno}
\makeatletter
\newtheorem{theorem}{Theorem}[section]

\newtheorem{lemma}{Lemma}[section]

\newtheorem{definition}{Definition}[section]

\newtheorem{example}{Example}[section]

\allowdisplaybreaks[4]

\begin{document}
\title[A sharp curvature estimate for minimal surfaces]{A sharp curvature estimate for minimal surfaces in $\mathbb{R}^3$}

\author{Zhixue Liu}
\address{School of Mathematical Sciences, Beijing University of Posts and Telecommunications, Beijing 100876, China; Key Laboratory of Mathematics and Information Networks (Beijing University of Posts and Telecommunications), Ministry of Education, China}
\email{zxliumath@bupt.edu.cn}

\subjclass[2020]{Primary 53A10; Secondary 30D35, 30F45}

\keywords{Minimal surface, Gauss map, ramification, curvature estimate}
\thanks{This work was supported by the National Natural Science Foundation of China (Grant  Nos.12261106 and 12471084).}

\begin{abstract}
We resolve an open question raised by H. Fujimoto 
concerning the sharp dependence of curvature estimates for minimal surfaces in $\mathbb{R}^{3}$ on the separation of the prescribed values of their Gauss maps.
Let $g$ denote the Gauss map of an oriented minimal immersion $X:M\rightarrow \mathbb{R}^3$. Given distinct points 
$a_1, \cdots, a_q\in\widehat{\mathbb{C}}$ and multiplicities $m_1,\cdots, m_q\in \{2,3,\cdots\}\cup\{\infty\}$, the Gauss map $g$  assumes the value $a_j$ with multiplicity at least  $m_j$, with the convention that $m_j=\infty$ 
means $g$ omits $a_j$.
We prove that if 
$\displaystyle \sum_{j=1}^q\left(1-\frac{1}{m_j}\right)>4,$
then there exists a universal positive constant $C$ such that
$\displaystyle |K(p)|^{1/2}\leq \frac{C}{d(p)L^3}, \quad (p\in M)$
where $K(p)$ is the Gaussian curvature, $d(p)$ is the intrinsic distance from $p\in M$ to the boundary, and 
$L:=\min\{[a_i,a_j];1\leq i<j\leq q\}$,
denotes  the minimal pairwise half-chordal  distance among the prescribed points.
This estimate removes the  $\log^{2}(1/L)$ factor present in Fujimoto’s curvature estimate and answers his question in the more general setting of ramified Gauss maps. The central tool is a refined weighted derivative estimate that takes advantage of the diameter of the prescribed configuration, combined with a rescaling argument and a comparison of conformal metrics. In addition, we demonstrate the optimality of the exponent $3$ by means of an example, even within the subclass of minimal immersions for which the Gauss map omits precisely four values and attains a fifth value at a single point with multiplicity two.
\end{abstract}

\maketitle

\section{Introduction}
Bernstein's theorem \cite{Bernstein} states that every entire minimal graph in $\mathbb R^3$ is a plane. The upward-pointing unit normal of a graph maps into an open hemisphere. This naturally raises the question: what portion of the unit sphere may be omitted by the Gauss map of a complete nonflat minimal surface ?
Osserman \cite{osserman1959} proved that a complete simply connected minimal surface in $\mathbb R^3$ must be planar if its Gauss map omits a nonempty open subset of the sphere. Using an argument originating with Ahlfors, he later established that the omitted set of the Gauss map of any complete nonflat minimal surface in $\mathbb R^3$ has logarithmic capacity zero \cite{osserman1961}. Since every finite subset of the sphere is of capacity zero, this result by itself yields no restriction on the number of omitted directions. Xavier \cite{xavier,xaviererratum} showed that at most six directions can be omitted. Fujimoto \cite{fujimoto1988} reduced this bound to four, which is sharp by  an example constructed by Osserman \cite{osserman1961}.\par

\medskip
Fujimoto's four-value theorem is a consequence of a curvature estimate that does not require completeness. 
Let $g$ denote the Gauss map of an oriented minimal immersion $X:M\rightarrow \mathbb{R}^3$. 
 Fujimoto \cite{fujimoto1988} (see also \cite{fujimoto1992}) proved that if $g$ omits  five distinct points, 
there exists a  constant $C$ depending on   five distinct points  such that
$$|K(p)|^{1/2}\leq \frac{C}{d(p)},\qquad p\in M,$$
where $K(p)$ is the Gaussian curvature and $d(p)$ is the intrinsic distance from $p\in M$ to the boundary.
If the surface is complete, then $d(p)=\infty$ for all $p\in M$, so the estimate enforces $K\equiv 0$, and the conclusion follows trivially.\par

\medskip
In \cite{defect}, Fujimoto introduced some new types
of modified defects $O$-defects and $H$-defects, and provided a defect relation for a holomorphic map from a Riemann surface into $\mathbb P^n(\mathbb C)$.
For a nonconstant $g$, define $m_g(a)$ to be the  multiplicity of an $a$-point of $g$, with the convention $m_g(a)=\infty$ when $g$ omits $a$. The $O$-defect is given by $\delta_g^O(a)=1-1/m_g(a)$, where $1/\infty=0$. Accordingly, an omitted value carries $O$-defect equal to one, whereas a value attained only at branch points has $O$-defect at least $1/2$.
Let $a_1,\dots,a_q\in\widehat{\mathbb C}$ be distinct, and assume $m_g(a_j)\geq m_j$ for each $m_j\in\{2,3,\dots\}\cup\{\infty\}$. For a complete nonflat minimal surface, comparing the $O$-defects with the $H$-defects gives
$$\gamma:=\sum_{j=1}^q\left(1-\frac1{m_j}\right)
\leq \sum_{j=1}^q\delta_g^O(a_j)
\leq \sum_{j=1}^q\delta_g^H(a_j)\leq 4.$$
For incomplete nonflat minimal surfaces, Fujimoto \cite{defect} derived a curvature estimate under the condition $\sum_j\delta_g^O(a_j)>4$, with a constant depending on the prescribed points and their associated $O$-defects. In particular, the inequality $\gamma>4$ is sufficient. This situation occurs, for instance, when four values are omitted and a fifth value is attained only at branch points.\par

\medskip
Kawakami \cite{kawakami} considered conformal metrics
$\mathrm ds^2=(1+|g|^2)^m|\omega|^2$
on open Riemann surfaces, where $g$ is meromorphic, $\omega$ is a holomorphic one-form, and $m$ is a positive integer. He obtained a curvature estimate for $\gamma>m+2$, with a constant depending on $m$, $\gamma$, and the prescribed target values. When $m=2$, this metric coincides exactly with the one induced by the Weierstrass representation for minimal surfaces in $\mathbb R^3$, and the threshold becomes $4$.
Chen, Li, Liu and Ru \cite[Theorem~2]{ChenLiLiuRu2021} obtained curvature estimates for the metrics induced by holomorphic curves that omit hyperplanes in projective space. On the projective line, hyperplanes reduce to points, and their result with $m=2$ recovers the classical five-value estimate.\par 

\medskip
Define
$$
L=\min_{i<j}[a_i,a_j],\qquad
[a_i,a_j]=\sin(\theta_{ij}/2),
$$
where $\theta_{ij}$ denotes the spherical angle between the corresponding unit vectors. 
Under the assumption $\gamma>4$, Fujimoto \cite{fujimoto1992,book} derived an explicit bound expressed in terms of $L$.

\begin{theorem}\cite{fujimoto1992,book}
Let $g$ denote the Gauss map of an oriented minimal immersion $X:M\rightarrow \mathbb{R}^3$. Given distinct points 
$a_1, \cdots, a_q\in\widehat{\mathbb{C}}$ and multiplicities $m_1,\cdots, m_q\in \{2,3,\cdots\}\cup\{\infty\}$, the Gauss map $g$  assumes the value $a_j$ with multiplicity at least  $m_j$, with the convention that $m_j=\infty$ 
means $g$ omits $a_j$.
We prove that if 
$$\sum_{j=1}^q\left(1-\frac{1}{m_j}\right)>4,$$
then there exists a universal positive constant $C$ such that
\begin{equation*} 
	|K(p)|^{1/2}  \le \frac{C}{d(p)}\cdot\frac{\log^2\frac{1}{L}}{L^3}  \qquad (p\in M).
\end{equation*}
where $K(p)$ is the Gaussian curvature, $d(p)$ is the intrinsic distance from $p\in M$ to the boundary, and 
$L:=\min\{[a_i,a_j];1\leq i<j\leq q\}$,
denotes  the minimal pairwise half-chordal  distance among the prescribed points.
\end{theorem}

\medskip
In 1992, H. Fujimoto \cite[p.428]{fujimoto1992} raised the question whether the logarithmic factor $\log^{2}(1/L)$ in his curvature estimate for minimal surfaces in $\mathbb R^3$ whose Gauss maps omit five prescribed points can be removed. In this paper, we give an affirmative answer to Fujimoto’s question and establish a sharp curvature estimate. 
The core of our approach consists in exploiting the geometric configuration of the prescribed points to refine Fujimoto’s weighted derivative estimate. Combining this refinement with an appropriate rescaling of the Gauss map and a comparison of the associated conformal metrics, we resolve the difficulties arising from configurations of arbitrarily small diameter and obtain the optimal dependence on $L$.
More precisely, we prove the following theorem:

\begin{theorem}\label{thm:main}
Let $g$ denote the Gauss map of an oriented minimal immersion $X:M\rightarrow \mathbb{R}^3$. Given distinct points 
$a_1, \cdots, a_q\in\widehat{\mathbb{C}}$ and multiplicities $m_1,\cdots, m_q\in \{2,3,\cdots\}\cup\{\infty\}$, the Gauss map $g$  assumes the value $a_j$ with multiplicity at least  $m_j$, with the convention that $m_j=\infty$ 
	means $g$ omits $a_j$.
	We prove that if 
	$$\sum_{j=1}^q\left(1-\frac{1}{m_j}\right)>4,$$
	then there exists a universal positive constant $C$ such that
\begin{equation}\label{eq:main}
	|K(p)|^{1/2}\leq \frac{C}{d(p)L^3}\qquad(p\in M).
\end{equation}
where $K(p)$ is the Gaussian curvature, $d(p)$ is the intrinsic distance from $p$ to the boundary, and 
$L:=\min\{[a_i,a_j];1\leq i<j\leq q\}$,
denotes  the minimal pairwise half-chordal  distance among the prescribed points.
\end{theorem}
\begin{example}[Fujimoto's truncated Enneper surfaces in \cite{fujimoto1992}]\label{ex:enneper}
Consider the Enneper immersion 
restricted to the disk $\Delta_R=\{z\in\mathbb{C}: |z|<R\}$,
where $R\geq 1$.
Its stereographically projected Gauss map is $g(z)=z$, therefore $g$ omits
the set of $\{R,iR,-R,-iR,\infty\}$. 
The minimum pairwise half-chordal distance among these omitted values is  $L_R=(1+R^2)^{-1/2}$. The induced metric is $\mathrm ds^2=(1+|z|^2)^2|\mathrm dz|^2$. The intrinsic distance from the center to the boundary is 
$d_R(0)=\int_0^R (1+r^2)\,dr=R+\frac{R^3}{3}$ and
 $|K_R(0)|=4$ for every $R$.
Consequently, for every $\eta>0$,
	$$|K_R(0)|^{1/2}d_R(0)L_R^{3-\eta}=\frac{2(R+R^3/3)}{(1+R^2)^{(3-\eta)/2}}\longrightarrow \infty\qquad (R\to\infty).$$
\end{example}
This example shows that no constant $C$, independent of the surface and the omitted points, can satisfy $|K(p)|^{1/2}d(p)\le C/L^{3-\eta}$. Equivalently, the exponent $3$ in the curvature estimate is sharp for truncated Enneper surfaces.\par

\medskip 
The paper is organized as follows.
In Section \ref{sec:parameters}, we reduce the multiplicity data to finitely many prescribed values and obtain a universal constant $\delta_*>0$ such that the excess of the total multiplicity defect over $4$ has a positive lower bound, independent of the multiplicities and the choice of points.
In Section \ref {sec:curvature}, we recall the Weierstrass representation of minimal surfaces in $\mathbb R^3$ and state the Gaussian curvature estimate. In Section \ref {sec:derivative}, assuming a positive uniform lower bound $D_0$ for the half-chordal diameter $D(E)$ of the prescribed value set E, we prove a weighted derivative estimate for the Gauss map and obtain a Gaussian curvature estimate involving the minimal pairwise half-chordal distance $L$.
Section \ref{prof-main} proves Theorem \ref{thm:main}. Using rotations, rescalings and case-by-case arguments, we construct an auxiliary conformal metric, compare it with the induced metric, and derive the  Gaussian curvature estimate without a positive lower-bound hypothesis on $D(E)$, with constant $C$ uniform in the prescribed value set and multiplicity data.
Section \ref {sharp-3} proves optimality of the exponent by constructing a family of incomplete minimal immersions for which the Gauss map omits exactly four prescribed values and takes one further value with multiplicity two.

\section{Reduction of the multiplicity data}\label{sec:parameters}

For the proof of the upper bound in Theorem \ref{thm:main}, we first reduce the multiplicity data. Let $N$ denote the original number of prescribed values, and set
$\nu_j=1-\frac{1}{m_j},\quad j=1,\ldots,N,$ where we adopt the convention that $1/\infty=0$. 
Since $\sum_{j=1}^{N}\nu_j>4$, we may choose the smallest positive integer $q$ such that
$$\sum_{j=1}^{q-1}\nu_j\leq 4
<\sum_{j=1}^{q}\nu_j.$$
We retain only the first q prescribed values together with their multiplicities and set
$$\gamma=\sum_{j=1}^{q}\nu_j.
$$
Since $1/2\leq\nu_j\leq1$, it follows that
$$
4<\gamma\leq q,\qquad
\frac{q-1}{2}\leq\sum_{j=1}^{q-1}\nu_j\leq4,
$$
and
$$
\gamma=\sum_{j=1}^{q-1}\nu_j+\nu_q\leq5.
$$
Consequently,
$$
5\leq q\leq9,\qquad 4<\gamma\leq5.
$$
Moreover, the minimal separation $L$ among the retained values satisfies
$$
L:=\min_{1\leq i<j\leq q}[a_i,a_j]
\geq\min_{1\leq i<j\leq N}[a_i,a_j].
$$
Thus, it suffices to establish the desired curvature estimate for the reduced data.

\begin{lemma}\label{lem-universal}
There exists a universal constant $\delta_*>0$ such that
$$
\gamma\geq4+\delta_*
$$
for every such reduced tuple of multiplicities. 
\end{lemma}

\begin{proof}
Suppose, for contradiction, that
$$
\delta_*:=\inf(\gamma-4)=0,
$$
where the infimum is taken over all reduced tuples satisfying the above conditions. Then there exists a sequence of such tuples
$$
(m_{1,n},\ldots,m_{q_n,n})
$$
for which
$$
4<\gamma_n:=
\sum_{j=1}^{q_n}\left(1-\frac{1}{m_{j,n}}\right)
<4+\frac{1}{n}.
$$
Since $5\leq q_n\leq9$, we may pass to a subsequence so that $q_n=q$ is constant.\par

\medskip
As each $m_{j,n}$ belongs to $\{2,3,\ldots\}\cup\{\infty\}$, a successive extraction of subsequences allows us to assume that, for each $j=1,\ldots,q$, the sequence $\{m_{j,n}\}_{n=1}^{\infty}$ is either constant or tends to infinity. Indeed, if some value occurs infinitely often, we may pass to a constant subsequence. Otherwise, every bounded subset of $\{2,3,\ldots\}$ contains only finitely many terms of the sequence, and hence $m_{j,n}\to\infty$.
Set
$$
\nu_{j,n}=1-\frac{1}{m_{j,n}}
\quad\text{and}\quad
\nu_j^*=\lim_{n\to\infty}\nu_{j,n}.
$$
Then $\nu_{j,n} \le \nu_j^*$ for all $j=1,\dots,q$. 
Equality holds when $\{m_{j,n}\}$ is constant, while $\nu_j^* = 1$ whenever $m_{j,n}\to\infty$. 
It follows that
\begin{align*}
	4<\gamma_n
	&=\sum_{j=1}^{q}\nu_{j,n}\leq\sum_{j=1}^{q}\nu_j^*=\lim_{k\to\infty}\sum_{j=1}^{q}\nu_{j,k}=\lim_{k\to\infty}\gamma_k=4,
\end{align*}
which is a contradiction. This proves the proof of Lemma \ref{lem-universal}.
\end{proof}

From Lemma \ref{lem-universal}, 
we may assume 
$$5\leq q\leq9,\qquad
4+\delta_*\leq\gamma\leq5,
$$
where $\delta_*>0$ is a universal constant independent of the prescribed values and their multiplicities.
We now set
\begin{equation}\label{eq:parameters}
\epsilon=\min\left\{\frac{\delta_*}{8},\frac{1}{10}\right\},\qquad
t=\frac{4+\epsilon}{\gamma},\qquad s=\frac{4+\epsilon/2}{\gamma},
\qquad \beta_j=t\nu_j,\qquad \alpha_j=s\nu_j .
\end{equation}
Since $\gamma\geq4+8\epsilon$ and $\gamma\leq5$, these parameters satisfy
\begin{equation}\label{eq:weights}
0<s<t<1,\qquad \frac{2}{5}\leq\beta_j<1,\qquad
\beta_j-\alpha_j=\frac{\epsilon\nu_j}{2\gamma}\ge\frac{\epsilon}{20},
\qquad
1-s\geq\frac{3\epsilon}{2}.
\end{equation}
The last inequality follows from $(\gamma-4-\epsilon/2)/\gamma\ge(15\epsilon/2)/5$.\par

\medskip
The careful selection of the auxiliary parameters above is crucial to the proof of Theorem \ref{thm:main}. The key point is to use the uniform gap between $\gamma$ and $4$ in order to derive a curvature estimate without  logarithmic terms, with a universal constant independent of the prescribed values and their multiplicities.

\section{The induced metric and the curvature estimate}\label{sec:curvature}
Let $X=(x_1,x_2,x_3):M\to\mathbb{R}^3$ be a minimal immersion, where $M$ is a smooth oriented two-manifold without boundary.
The induced metric and the orientation determine a conformal structure on $M$. Choose a positively
oriented conformal coordinate
 $z=u+iv$, $M$ can be regarded as a Riemann surface.
Set
$$\frac{\partial X}{\partial z}=X_z=(x_{1z},x_{2z},x_{3z}),\qquad h=x_{1z}-i x_{2z},\qquad \omega=h\mathrm dz.$$
By minimality of $X$, each coordinate function $x_j$ is harmonic, and hence the complex derivatives $x_{jz}$ are holomorphic. \par

\medskip
On the open subset $\{h\neq 0\}$, define $g=x_{3z}/h$. 
Recall that $X_z=\tfrac12(X_u-iX_v)$. 
The conformality of $X$ gives
$$|X_u|=|X_v|,\qquad X_u\cdot X_v=0,$$
which is equivalent to the relation that
$\sum_{j=1}^3 x_{jz}^2=0$.
Moreover, 
$$x_{1z}+i x_{2z}=-g^2 h,\qquad x_{1z}-i x_{2z}=h.$$
Combining these identities with $x_{3z}=gh$, we obtain
\begin{equation}\label{equ-XZ}
	2X_z=h\bigl(1-g^2,\ i(1+g^2),\ 2g\bigr).
\end{equation}
Taking the normalized cross product, we get the oriented unit normal (the Gauss map)
$$\mathbf{n}=\frac{X_u\times X_v}{|X_u\times X_v|}
=\frac{\bigl(2\operatorname{Re}g,\ 2\operatorname{Im}g,\ |g|^2-1\bigr)}
{1+|g|^2}.$$
Thus, $g$ is the stereographic coordinate associated with the Gauss map $\mathbf{n}$, with the convention that the north pole corresponds to $\infty$. When no confusion arises, we also refer to the meromorphic function $g$ as the Gauss map of the corresponding minimal surface.\par

\medskip
Since $\mathrm dX=X_u\mathrm du+X_v\mathrm dv$, the induced metric is
$$\mathrm ds^2
=|X_u|^2\mathrm du^2+2(X_u\cdot X_v)\mathrm du\mathrm dv+|X_v|^2\,\mathrm dv^2.$$
Conformality implies $X_u\cdot X_v=0$ and $|X_u|=|X_v|$. Setting $\lambda=|X_u|=|X_v|$, we obtain
$$\mathrm ds^2=\lambda^2(\mathrm du^2+\mathrm dv^2)=\lambda^2|\mathrm dz|^2,$$
so that $\mathrm ds=\lambda|\mathrm dz|$.

\medskip
To determine $\lambda$, recall that $2X_z=X_u-iX_v$.
Together with the orthogonality $X_u\cdot X_v=0$, this yields
\begin{equation}\label{equ-XZ-1}
	|2X_z|^2=|X_u|^2+|X_v|^2=2\lambda^2.
\end{equation}
By (\ref{equ-XZ}),
\begin{align*}
	|2X_z|^2
	&=|h|^2\bigl(|1-g^2|^2+|1+g^2|^2+4|g|^2\bigr)\\
	&=|h|^2\bigl(2+2|g|^4+4|g|^2\bigr)\\
	&=2|h|^2(1+|g|^2)^2.
\end{align*}
Comparing (\ref{equ-XZ-1}) with the preceding identity, we find $\lambda=|h|(1+|g|^2)$. 
Recalling that $\omega=h\mathrm dz$, we conclude
\begin{equation}\label{metric}
\mathrm ds=\lambda|\mathrm dz|=(1+|g|^2)|h|\,|\mathrm dz|=(1+|g|^2)|\omega|.
\end{equation}

\medskip
For nonconstant $g$, $\omega$ is a globally holomorphic one-form. At a zero of $h$, the nullity condition forces $X_{3z}=0$, while regularity ensures $X_{1z}+iX_{2z}\neq 0$. The identity $g^2\omega = -(X_{1z}+iX_{2z})\,\mathrm dz$
then implies that $g$ has a pole and that $\omega$ vanishes to twice the order of this pole. 
Near such a pole, set $\xi=1/g$ and $\omega_\xi = g^2\omega$. 
Then the length element (\ref{metric}) becomes  $\mathrm ds=(1+|\xi|^2)|\omega_\xi|$, where $\omega_u$ is nonvanishing. Consequently, any holomorphic one-form paired with a meromorphic function satisfying this zero-pole relation defines a smooth positive metric $\mathrm ds^2$.\par

\medskip
For such a metric $\mathrm ds^2=\lambda^2|\mathrm dz|^2$,
the Gauss curvature formula $K = -\frac{\Delta\log\lambda}{\lambda^2}$ gives
\begin{equation}\label{eq:curvature}
	K = -\frac{4|g'|^2}{|h|^2(1+|g|^2)^4}.
\end{equation}
At a pole of $g$, one carries out the computation using $u$ and $\omega_u$ as above.

\section{A weighted derivative estimate on a disk}\label{sec:derivative}

In stereographic coordinates the half-chordal distance is
\begin{equation}\label{eq:chord}
[w,a]
=\frac{|w-a|}{\sqrt{1+|w|^2}\sqrt{1+|a|^2}},
\qquad
[w,\infty]=\frac{1}{\sqrt{1+|w|^2}}.
\end{equation}
 Write
$$
g^\#(z)=\frac{|g'(z)|}{1+|g(z)|^2},\qquad
\Delta_R=\{z\in\mathbb{C}:|z|<R\},\qquad H_R(z)=\frac{2R}{R^2-|z|^2}.
$$

\begin{definition}
Let $E=\{a_1,\ldots,a_q\}$ be a set of distinct points in $\widehat{\mathbb C}$. For each $j$, let $n_j\in\mathbb S^2$ denote the point corresponding to $a_j$.
We define the half-chordal diameter of $E$ by
$$D(E):=\max_{1\leq i<j\leq q}[a_i,a_j]=\max_{1\leq i<j\leq q}\frac{\|n_i-n_j\|}{2}.$$
\end{definition}

We begin by establishing a weighted derivative estimate for meromorphic functions on a disk under the  assumption that the half-chordal diameter $D(E)$ of $E$  is bounded below by a positive constant. It is usefull  to control one of the factors in the auxiliary product uniformly. As a consequence, we obtain an estimate with the exponent $27/10<3$, which will play a crucial role in the rescaling argument in Section \ref{prof-main}.

\begin{lemma}\label{lem:disk}
Let $(a_j,m_j)_{j=1}^{q}$ be reduced data as in Section \ref{sec:parameters},
and let $\alpha_j$ be the weights defined by (\ref{eq:parameters}).
Set
$$
E=\{a_1,\ldots,a_q\},
\qquad
L=\min_{1\leq i<j\leq q}[a_i,a_j],
$$
and assume that $D(E)\geq D_0>0$.
Let $g$ be a nonconstant meromorphic function on $\Delta_R$,
where $0<R<\infty$.
Assume that, for each $j=1,\ldots,q$, every preimage of
$a_j$ under $g$ has multiplicity at least $m_j$, with the
convention that $m_j=\infty$ means that $g$ omits $a_j$.
Define
$$F(z):=\frac{g^\#(z)}
	{\displaystyle\prod_{j=1}^{q}[g(z),a_j]^{\alpha_j}},
	\qquad z\in\Delta_R\setminus g^{-1}(E).
	$$
	Then $F$ admits a continuous extension to $\Delta_R$
	that vanishes on $g^{-1}(E)$.
	Moreover, the extended function satisfies
	\begin{equation*}\label{eq:weighted-derivative}
		F(z)\leq\frac{A_0}{L^{27/10}}H_R(z),
		\qquad z\in\Delta_R,
	\end{equation*}
	where $A_0>0$ is a constant depending only on $D_0$.
\end{lemma}

\begin{proof}[The proof of Lemma \ref{lem:disk}]
Recall the choice of some parameters in (\ref{eq:parameters}).
It follows from $t\geq 4/5$ and $\nu_j\geq 1/2$ that
\begin{equation}\label{para-set}
S:=\sum_{j=1}^q\beta_j=4+\epsilon\le\frac{41}{10}, \qquad\frac{2}{5}\leq\beta_j<1,\qquad\beta_j-\alpha_j=\frac{\epsilon\nu_j}{2\gamma}\geq\frac{\epsilon}{20}.
\end{equation}
On $\Delta_R\setminus g^{-1}(E)$, we define
\begin{equation}\label{define-V}
V(z)=\frac{g^\#(z)}{\prod_{j=1}^q\Bigl([g(z),a_j]\bigl(5-\log([g(z),a_j]^2)\bigr)\Bigr)^{\beta_j}}.
\end{equation}
Suppose that $g(z_0)=a_j$ with multiplicity $k(\geq m_j)$.
If $a_j$ is finite, there exists  $c\ne0$ such that
$$g(z)=a_j+c(z-z_0)^k+O(|z-z_0|^{k+1}),\qquad g'(z)=kc(z-z_0)^{k-1}+O(|z-z_0|^k).$$
Recall the formulas 
$$[g(z),a_j]=\frac{|g(z)-a_j|}{\sqrt{1+|g(z)|^2}\sqrt{1+|a_j|^2}},\qquad g^\#(z)=\frac{|g'(z)|}{1+|g(z)|^2}.$$
If $a_j=\infty$, then $1/g$ has a zero of order $k$ at $z_0$.
Using the identities 
$[g,\infty]=[1/g,0]$ and $(1/g)^\#=g^\#$,
we reduce the argument to the case of $1/g$.
Therefore, 
 $V(z)$ may be  rewritten  as
$O(|z-z_0|^{k(1-\beta_j)-1})$ 
 in a neighbourhood of $z_0$.
Since $1-\beta_j>0$ and $k\geq m_j$, 
$$k(1-\beta_j)-1\geq m_j(1-\beta_j)-1=(m_j-1)(1-t)>0,$$
which implies  $V(z)\to0$ as $z\to z_0$. 
The corresponding exponent for $F(z)$
is $k(1-\alpha_j)-1$.
As  $\alpha_j<\beta_j,$ $F(z)\to0$ as well.
Since an omitted value has no preimages, these arguments establish that $V(z)$ and $F(z)$ extend continuously to every point of $g^{-1}(E)$.

\bigskip
Suppose first that $w$ and $a_j$ are finite and  $w\ne a_j$. 
Recall the identity for the half-chordal distance:
 $$-\log([w,a_j]^2)=\log(1+|w|^2)+\log(1+|a_j|^2)-\log|w-a_j|^2.$$
Observe that the final term is harmonic away from $a_j$. 
Using the Laplacian formula $\Delta_w=4\partial_{\bar w}\partial_w$, 
we compute
\begin{equation}\label{equ-la}
 \Delta_w\bigl(-\log([w,a_j]^2)\bigr)=4\partial_{\bar w}\left(\frac{\bar w}{1+|w|^2}\right)=\frac{4}{(1+|w|^2)^2}.
 \end{equation}
For the w-derivative, 
$$\partial_w\bigl(-\log([w,a_j]^2)\bigr)=\frac{\bar w}{1+|w|^2}-\frac{1}{w-a_j}=-\frac{1+a_j\bar w}{(1+|w|^2)(w-a_j)}.$$ 
Since $-\log([w,a_j]^2)$ is real-valued,
$$\left|\nabla_w\bigl(-\log([w,a_j]^2)\bigr)\right|^2=4| \partial_w\bigl(-\log([w,a_j]^2)\bigr)|^2.$$
Applying  
$$|1+a_j\bar w|^2=(1+|w|^2)(1+|a_j|^2)-|w-a_j|^2,$$
we therefore obtain
\begin{align}\label{equ-grad}
\left|\nabla_w\bigl(-\log([w,a_j]^2)\bigr)\right|^2&=\frac{4}{(1+|w|^2)^2}\left(\frac{(1+|w|^2)(1+|a_j|^2)}{|w-a_j|^2}-1\right)\nonumber\\&=\frac{4([w,a_j]^{-2}-1)}{(1+|w|^2)^2}.
\end{align}
When $a_j=\infty$, 
we have 
$$-\log([w,\infty]^2)=\log(1+|w|^2),\qquad[w,\infty]^{-2}-1=|w|^2.$$
One may readily verify that 
(\ref{equ-la}) and (\ref{equ-grad})  hold for  $a_j=\infty$.

\medskip
For a positive $C^2$ function $f$, the following identity holds.
\begin{equation*}\label{equ-2}
	\Delta(-\log f)=-\frac{\Delta_ f}{f}+\frac{|\nabla f|^2}{f^2}.
\end{equation*}
Applying it to $5-\log([w,a_j]^2)$ and using (\ref{equ-la}) and (\ref{equ-grad}), 
we deduce
\begin{align}\label{equ-3}
	&\Delta_w\left(-\tfrac12\log([w,a_j]^2)-\log\bigl(5-\log([w,a_j]^2)\bigr)\right)\nonumber\\
	&\quad=\frac{4}{(1+|w|^2)^2}\left(\frac{1}{2}-\frac{1}{5-\log([w,a_j]^2)}+\frac{[w,a_j]^{-2}-1}{\bigl(5-\log([w,a_j]^2)\bigr)^2}\right).
\end{align}
Now consider points $z$ such that $V(z)>0$ and $g(z)$ is finite.
At such a point, $g(z)\not\in E$ and $g'(z)\neq 0$, so $\log|g'|$ is  harmonic in a neighborhood of $z$.
Take the logarithm of $V(z)$, 
we obtain
\begin{align*}
\Delta_z\log V(z)&=\Delta_z\log g^\#(z)\\
&+\sum_{j=1}^q \beta_j\Delta_z\left(-\frac{1}{2}\log ([g(z),a_j]^2)-\log(5-\log[g(z),a_j]^2)\right)
\end{align*}
The holomorphicity of $g$ gives
\begin{align*}
	\Delta_z&\left(-\frac{1}{2}\log ([g(z),a_j]^2)-\log(5-\log[g(z),a_j]^2)\right)\\
	&=|g'(z)|^2\Delta_w\left(-\frac{1}{2}\log ([w,a_j]^2)-\log(5-\log[w,a_j]^2)\right)|_{w=g(z)}.
\end{align*}
Combining this with  (\ref{equ-3}) and the identity
$$\Delta_z\log g^\#(z)=\Delta_z\log|g'(z)|-\Delta_z\log(1+|g(z)|^2)=-4(g^\#(z))^2,$$
we obtain
\begin{align*}
\Delta_z\log V(z)
&=-4(g^\#(z))^2\\
&+\sum_{j=1}^q 4\beta_j(g^\#(z))^2\left(\frac{1}{2}-\frac{1}{5-\log([g(z),a_j]^2)}+\frac{[g(z),a_j]^{-2}-1}{\bigl(5-\log([g(z),a_j]^2)\bigr)^2}\right)\\
&=4(g^\#(z))^2\Bigg(\frac{S-2}{2}+\sum_{j=1}^q\frac{\beta_j}{[g(z),a_j]^2\bigl(5-\log([g(z),a_j]^2)\bigr)^2}\\
&-\sum_{j=1}^q\beta_j\left[\frac{1}{5-\log([g(z),a_j]^2)}+\frac{1}{\bigl(5-\log([g(z),a_j]^2)\bigr)^2}\right]\Bigg),
\end{align*}
where  $S=\sum_{j=1}^q\beta_j\in(4,\frac{41}{10}]$ is specified in (\ref{para-set}).
Thus,  $\frac{S-2}{2}>1$ and 
$$
\left[\frac{1}{5-\log([g(z),a_j]^2)}+\frac{1}{\bigl(5-\log([g(z),a_j]^2)\bigr)^2}\right]\leq\frac1{5}+\frac1{5^2}
$$
Hence,
$$S\left(\frac1{5}+\frac1{5^2}\right)\le\frac{41}{10}\left(\frac1{5}+\frac{1}{5^2}\right)<1.$$
It follows that
\begin{align}\label{equ-5}
\Delta_z\log V(z)\geq 4(g^\#(z))^2\sum_{j=1}^q\frac{\beta_j}{[g(z),a_j]^2\bigl(5-\log([g(z),a_j]^2)\bigr)^2}.
\end{align}

At a pole where $V(z)>0$, we perform the preceding calculation after rotating the target sphere so that $g(z)$ becomes finite in the new coordinate chart. Rotating $g$ along with all target values $a_j$ preserves half-chordal distances and the spherical derivative $g^\#(z)$. Therefore,  (\ref{equ-5}) holds everywhere on $\{z:V(z)>0\}$.

\bigskip
Fix $w=g(z)\notin E$, and choose $a\in E$ such that $$[w,a]=\min_{1\leq j\leq q}[w,a_j].$$ 
By the diameter assumption, there
exist $c,d\in E$ such that $[c,d]\ge D_0$. 
Since
$$D_0\le[c,d]\le[c,a]+[a,d],$$
we may choose  $b\in \{c,d\}$ such that $[a,b]\geq D_0/2$. The choice of $a$ gives
$$[a,b]\leq [a,w]+[w,b]\leq 2[w,b],$$
and hence $[w,b]\geq D_0/4$. More generally, for every $a_j\neq a$,
$$L\le[a,a_j]\leq [a,w]+[w,a_j]\leq 2[w,a_j],$$
so that $[w,a_j]\geq L/2$. 
Using $5-\log([w,a_j]^2)\geq5$, we obtain
\begin{align*}
	\frac{1}{[w,b]^2\bigl(5-\log([w,b]^2)\bigr)^2}&\leq(\frac{5D_0}{4})^{-2},\\
	\frac{1}{[w,a_j]^2\bigl(5-\log([w,a_j]^2)\bigr)^2}&\leq (\frac{5L}{2})^{-2}\leq L^{-2}\qquad(a_j\neq a).
	\end{align*}
Define

$$B_0=\max\left\{1,\left(\frac{5D_0}{4}\right)^{-2}\right\},\qquad Q=\max_{1\leq j\le q}\frac{1}{[w,a_j]^2\bigl(5-\log([w,a_j]^2)\bigr)^2}.$$
For each $j$, set
$$V_{a_j}(z)=\frac{1}{\prod_{j=1}^q\Bigl([w,a_j]^2\bigl(5-\log([w,a_j]^2)\bigr)^2\Bigr)^{\beta_j}},$$
where the exponents $\beta_j$ are the weights associated with the points $a_j$, as defined in \eqref{eq:parameters}.
Write $\beta_a$ and $\beta_b$ for the weights corresponding to $a$ and $b$, respectively. Then

$$V_a(z)\leq Q^{\beta_a},\qquad V_b(z)\leq B_0^{\beta_b}\le B_0,$$
and for all $a_j\neq a$,
$$V_{a_j}(z)\leq L^{-2\beta_{j}},\qquad V_{a_j}(z)\leq Q^{\beta_{j}}.$$
In particular, for $a_j\notin\{a,b\}$, $V_{a_j}(z)$ admits both bounds $Q^{\beta_j}$ and $L^{-2\beta_j}$.
Therefore, for any constant $0<\theta<1$,
$$V_{a_j}(z)\leq Q^{\beta_{j}\theta}L^{-2\beta_{j}(1-\theta)}.$$
Combining these estimates, we obtain
\begin{align*}
	\prod_{j=1}^qV_{a_j}(z)
	\leq B_0Q^{\beta_a+\theta(S-\beta_a-\beta_b)}
	L^{-2(1-\theta)(S-\beta_a-\beta_b)}.
\end{align*}
Now, we choose $\theta$ such that
$$\theta=\frac{1-\beta_a}{S-\beta_a-\beta_b}\in(0,1),$$
which gives $\beta_a+\theta(S-\beta_a-\beta_b)=1$.
Consequently,
\begin{align*}
	\prod_{j=1}^qV_{a_j}(z)
	\leq B_0Q
	L^{-2(S-\beta_b-1)}.
\end{align*}
From (\ref{para-set}), we obtain
$$\frac{2}{5}Q\leq\sum_{j=1}^q\frac{\beta_j}{[w,a_j]^2\bigl(5-\log([w,a_j]^2)\bigr)^2},$$
and
$$S-\beta_b-1\le 4+\frac1{10}-\frac25-1=\frac{27}{10}.$$
Since $0<L\le1$, it follows that
\begin{equation}\label{product-sum}
\prod_{j=1}^qV_{a_j}(z)\leq \frac52B_0L^{-27/5}\sum_{j=1}^q\frac{\beta_j}{[w,a_j]^2\bigl(5-\log([w,a_j]^2)\bigr)^2}.
\end{equation}
We evaluate inequality
 (\ref{product-sum}) at  $w=g(z)$  and multiply by $(g^\#)^2$. 
Using  (\ref{equ-5}) and  the definition (\ref{define-V}), 
we  compare $\Delta\log V(z)$ and $V(z)^2$ to get
$$\Delta\log V(z)\geq\frac{8}{5B_0}L^{27/5}V(z)^2\qquad\text{on }\{z:V(z)>0\}.$$
Define
$W(z)=\frac{L^{27/10}V(z)}{\sqrt{B_0}}$.
Then
$$\Delta\log W(z)=\Delta\log V(z)\geq\frac{8}{5}W(z)^2\geq W(z)^2\qquad\text{on }\{z:W(z)>0\}.$$

\bigskip
For $0<r<R$, we consider the function $\frac{W}{H_r}$ defined on the disk $\Delta_r$. By definition,
$$\frac{W(z)}{H_r(z)}=\frac{r^2-|z|^2}{2r}\,W(z).$$
Thus $\frac{W}{H_r}$ extends continuously to  $\overline{\Delta_r}$ and vanishes on the boundary $\partial\Delta_r$. 
We use the maximum principle in the form of the Ahlfors-Schwarz comparison argument \cite{ahlfors}.
If the quotient $\frac{W}{H_r}$ attains a value larger than $1$ somewhere in $\Delta_r$,
it attains its
maximum  at an  interior point $z_0$ of $\Delta_r$ with   $W(z_0)>H_r(z_0)>0$. At such an interior maximum point $z_0$, the logarithm of the quotient also possesses a local maximum, so the Laplacian satisfies
$$\Delta\log\left.\left(\frac{W(z)}{H_r(z)}\right)\right|_{z=z_0}\leq0.$$
On the other hand, a direct computation yields
$$\Delta\log H_r(z)=\frac{4r^2}{(r^2-|z|^2)^2}=H_r^2(z).$$
Combining this with the differential inequality satisfied by $W(z)$, we obtain at the same interior point
$$\Delta\log\left.\left(\frac{W(z)}{H_r(z)}\right)\right|_{z=z_0}\geq W^2(z_0)-H_r^2(z_0)>0,$$
which is a contradiction. 
Hence, $W(z)\leq H_r(z)$ on $\Delta_r$. 
Letting $r\to R$,  we have
$$V(z)\leq\sqrt{B_0}\,L^{-27/10}H_R(z).$$
Recall the definition of $F(z)$, 
$$F(z)=V(z)\prod_{j=1}^q[g(z),a_j]^{\beta_j-\alpha_j}\bigl(5-\log([g(z),a_j]^2)\bigr)^{\beta_j}\qquad (g(z)\not\in E).$$
Set $y=\log(1/[g(z),a_j])\geq0$. 
Under  the assumptions
 $$\beta_j-\alpha_j\geq\frac{\epsilon}{20},\qquad 0<\beta_j<1,$$
we have
\begin{align*}
[g(z),a_j]^{\beta_j-\alpha_j}\bigl(5-\log([g(z),a_j]^2)\bigr)^{\beta_j}\leq e^{-\frac{\epsilon y}{20}}(5+2y).
\end{align*}
The right-hand side is continuous on $[0,\infty)$ and tends to $0$ as $y\to\infty$, so it has a finite maximum. Since $\epsilon$ is fixed uniformly and $q\leq 9$, the product is bounded by an absolute constant. Together with the factor $\sqrt{B_0}$, this yields a constant $A_0$ depending only on $D_0$, and therefore
$$F(z)\le A_0L^{-27/10}H_R(z).$$
On $g^{-1}(E)$, the continuously extended function $F(z)$ vanishes, so the same inequality remains valid there.
\end{proof}

\begin{definition}\cite{book}
A  continuous curve $r(t):[0,1)\to M$  is called {\it divergent} in $M$
if, for every compact set $K\subset M$, there is some $t_0\in[0,1)$ such that $r(t)\not\in K$ for any $t_0\geq t<1$.
For $p\in M$, let $d(p)$ be the infimum of the lengths of all divergent curves in $M$ starting at $p$, with $\inf\emptyset=+\infty$.
We call $d(p)$ the intrinsic 
distance  from  $p$ to the boundary  of $M$.
\end{definition}

\begin{definition}\cite{osserman1961}
A surface with a Riemannian metric is {\it complete}
	if every continuous curve which is divergent in $M$ has infinite length.
\end{definition}

We use the following form of Fujimoto's flat-disk lemma \cite[Lemma~1.6.7]{book}.

\begin{lemma}\cite[Lemma~1.6.7]{book}\label{lem:flat}
Let $M$ be an open Riemann surface equipped with a flat conformal metric $\mathrm d\sigma^2$. For every $p\in M$, there exist a radius $R\in(0,\infty]$ and a local diffeomorphism
$$
\Phi:\Delta_{R}\longrightarrow U,\qquad
\Delta_{R}=\{w\in\mathbb{C}:|w|<R\},
$$
onto an open neighborhood $U$ of $p$ with $\Phi(0)=p$. The map $\Phi$ is a local isometry, so
$$\Phi^*(\mathrm d\sigma^2)=|\mathrm dw|^2.$$
Moreover, there exists $a_0\in\mathbb{C}$ with $|a_0|=1$ such that the image under $\Phi$ of the radial curve $w=a_0s$, $0\le s<R$, is divergent in $M$.
\end{lemma}

We now pass from the disk estimate to an intrinsic curvature bound. Following Fujimoto \cite{fujimoto1992}, we introduce an auxiliary flat metric, choose a radius whose image under a local isometry is divergent, and estimate the length of this image in the original metric. A related argument for the generalized Gauss map of a harmonic immersion appears in Chen, Liu and Ru \cite[proof of Theorem~3.3]{ChenLiuRu2020}.

\begin{theorem}\label{lem:separated}
Let $g$ be a meromorphic function and 
$\omega$ is a holomorphic one-form on a  Riemann surface $M$.
Assume that 
\begin{equation*}
	\mathrm ds^2=(1+|g|^2)^2|\omega|^2,
\end{equation*}
define a smooth positive metric
on $M$.
Let $E=\{a_1,\ldots,a_q\}\subset\widehat{\mathbb C}$.
For each $j$ with $1<m_j\leq \infty$, assume that $g$ does not attain the value $a_j$ with multiplicity less than $m_j$.
If $m_j=\infty$, assume that $g$ omits $a_j$.
Set $L=\min_{i<j}[a_i,a_j]$. Assume that $\infty\in E$, and that the half-chordal diameter of $E$ is bounded below by a fixed constant $D_0\in(0,1]$.
Denote by $K(p)$ the Gaussian curvature of $ds$, and by $d(p)$ the infimum of the $ds$-lengths of all curves emanating from $p\in M$ and divergent in $M$.
For every point $p\in M$, there exists a constant $C=C(D_0)>0$ such that
\begin{equation}\label{eq:separated}
		|K(p)|^{1/2}\leq \frac{C}{d(p)L^{\frac{27}{10}}}
	\end{equation}
holds for every $p\in M$.	
\end{theorem}

\begin{proof}[Proof of Theorem \ref{lem:separated}]
The estimate in Theorem \ref{lem:separated} is trivial if $K(p)=0$. Fix a point $p$ such that $|K(p)|>0$, and let $U$ denote the connected component of $\{|K|>0\}$ containing $p$.
By our assumptions: if $m_j=\infty$, then $g$ omits $a_j$; if $m_j<\infty$, then $g$ does not attain $a_j$ with multiplicity less than $m_j>1$. This implies that every preimage of such an $a_j$ is a zero of $g'$ and satisfies $K=0$. One therefore deduces that the restriction $g|_U$ omits the set $E$. In particular, since $\infty\in E$, $g$ is holomorphic on $U$.
Define
\begin{align*}
	\mathrm d\sigma=\left(
	\frac{2\prod_{j=1}^q [g,a_j]^{\alpha_j}}{|K|^{1/2}}
	\right)^{\frac{4}{\epsilon}} \mathrm ds.
\end{align*}
One may verify that $\mathrm d\sigma$ is a smooth positive metric on $U$.
After relabeling the target values so that $a_q=\infty$, take a local coordinate $\zeta$ on $U$ such that $\omega=h\,\mathrm d\zeta$ and hence $\mathrm ds=|h|(1+|g|^2)|\mathrm d\zeta|$.
By the definition of the half-chordal distance \eqref{eq:chord} and the curvature formula \eqref{eq:curvature},
$\mathrm d\sigma$ may be rewritten as
\begin{align}\label{flat-metric}
	\mathrm d\sigma=|h|^{1+\frac{4}{\epsilon}}|g'|^{-\frac{4}{\epsilon}}\cdot \prod_{j=1}^{q-1}\left(\frac{|g-a_j|}{\sqrt{1+|a_j|^2}}\right)^{\frac{4}{\epsilon}\alpha_j}
	|\mathrm d\zeta|.
\end{align}
Since $h$, $g'$, and each $g-a_j$ ($1\leq j<q$) are nonvanishing on $U$, the logarithm of the density of $\mathrm d\sigma$ is harmonic. Consequently, $\mathrm d\sigma$ is a flat metric on $U$.
	
\medskip
Let $p_0$ be a critical point of $g$, and choose a local coordinate $\zeta$ such that $\zeta(p_0)=0$.
Write $g(p_0)=a$.
If $a$ is finite, then for a neigbourhood of $p_0$,  Taylor expansion of $g$ can be given as 
$$g(\zeta)=a+c\zeta^k+O(|\zeta|^{k+1}),\quad  g'(\zeta)=ck\zeta^{k-1}+O(|\zeta|^{k}),$$
where $c\neq0$ is a constant and $k\geq 2$ is the order of vanishing of $g-a$.
The same estimate holds at poles after passing to $1/g$. \par
	
\smallskip
Now, suppose first that $g(p_0)=a_j\in E$. 
By the multiplicity assumption, $k\geq m_j$.
In a punctured neighbourhood of $p_0$ in $U$, 
there exists a positive function $T_1(\zeta)$ such that
\begin{align*}
\mathrm d\sigma=\frac{T_1(\zeta)}{|\zeta|^{\frac{4}{\epsilon}\bigl(k(1-\alpha_j)-1\bigr)}}|\mathrm d\zeta|.
	\end{align*}
Substitute  $\alpha_j=s(1-1/m_j)$ from \eqref{eq:parameters} together with the weight estimates in  \eqref{eq:weights},
\begin{equation*}
		k(1-\alpha_j)-1
		\geq m_j(1-\alpha_j)-1
		=(m_j-1)(1-s)
		\geq\frac{3\epsilon}{2}.
\end{equation*}
Hence the exponent of the singularity of  $\mathrm d\sigma$ is  at least $6$.
If  instead $g(p_0)\notin E$, then is a positive function $T_2(\zeta)$ near $p_0$ satisfying
\begin{equation*}
\mathrm d\sigma=\frac{T_2(\zeta)}{|\zeta|^{\frac{4}{\epsilon}(k-1)}}|\mathrm d\zeta|.
\end{equation*}
For $k\geq 2$ and our choice of $\epsilon$, the singularity exponent is at least 1.

\smallskip
In both cases, 
we obtain constants
 $c>0$ and $a\geq 1$ such that $\mathrm d\sigma\ge c|\zeta|^{-a}|\mathrm d\zeta|$ in a neighbourhood of $p_0$.
 Fix a sufficiently small coordinate radius $r_0>0$. Since $|\mathrm d|\zeta||\leq |\mathrm d\zeta|$, the $\mathrm d\sigma$-length of any curve segment joining  the circle $|\zeta|=r_0$ to $|\zeta|=r<r_0$ admits the lower bound
\begin{equation*}
		c\int_r^{r_0} t^{-a}\mathrm dt.
\end{equation*}
This lower bound diverges as $r\to 0^+$. It follows that no curve of finite $\mathrm d\sigma$-length can accumulate at $p_0$.

\medskip
Apply Lemma \ref{lem:flat} to the flat metric $\mathrm d\sigma$ on $U$. 
For any $p\in U$,
there exists a local diffeomorphism $\Phi:\Delta_R\to U(0<R\leq \infty)$ satisfying $\Phi(0)=p$. 
Let $z$ be a coordinate on the disk, $\zeta=\Phi(z)$.
We pull all relevant objects back to $\Delta_R$ and keep  the same notation for their pullbacks. Observe that the local multiplicities of $g$ are preserved under composition with the local biholomorphism $\Phi$.
If $R=\infty$, we may apply Lemma \ref{lem:disk}
to each finite subdisk $\Delta_{R_0}\subset \mathbb{C}$.
Therefore, 
\begin{equation*}
	F(0)=\frac{g^\#(0)}{\displaystyle\prod_{j=1}^q[g(0),a_j]^{\alpha_j}}\leq \frac{2A_0}{ R_0L^{27/10}}.
\end{equation*}
Letting $R_0\to\infty$, we conclude that $F(0)=0$. 
Recall from (\ref{eq:curvature}) that 
$$K=-\frac{4|g'|^2}{|h|^2(1+|g|^2)^4}=-4\left(\frac{g^\#}{|h|(1+|g|^2)}\right)^2,$$
so
$K(0)=0$.
This contradicts the assumption $p\in U$.
Therefore $R<\infty$, and
\begin{equation}\label{curvature-p}
	F(0)\leq\frac{2A_0}{ RL^{27/10}}.
\end{equation}
By  Lemma~\ref{lem:flat}, there exists a complex number $a_0\in\mathbb C$, $|a_0|=1$,
the $\Phi-$image $\Gamma_{a_0}(R)$ of the line
$L(R)=\{z=a_0r: 0\leq r< R\}$ 
is divergent in $U$.
Since $\Phi$ is a local isometry
with respect to $\d d\sigma$,
the 
$\d d\sigma$-length of $\Gamma_{a_0}(R)$ equals $R$.
We claim that $\Gamma_{a_0}(R)$ also diverges in $M$.
If this were false,
there would exist 
a sequence $r_n\to R$ such that $\Gamma_{a_0}(r_n)\to p_0\not\in U$. 
Since $\Gamma_{a_0}(r_n)\in U$ for all $n$ and the curvature $K$ is continuous,
we obtain 
$K(p_0)=0$.
Hence,
$p_0$ is a critical point of $g$. 
From the preceding analysis, 
no curve of finite $\mathrm d\sigma$-length can accumulate at any critical point $p_0$ of $g$.
This contradicts the finiteness of $R$.
Therefore $\Gamma_{a_0}(R)$ belongs to the family of admissible curves used in the definition of $d(p)$.

\medskip
Since $\Phi$ is a local isometry with respect to $\mathrm d\sigma$, we denote its pullback $\Phi^\ast \mathrm d\sigma$ again by $\mathrm d\sigma$. By the local-isometry property of $\Phi$, we have
$\mathrm d\sigma=|\mathrm d z|$. 
By (\ref{flat-metric}), we obtain
\begin{equation}\label{equ-22}
\left|\frac{\mathrm dz}{\mathrm d\zeta}\right|=|h|\left(\frac{	\prod_{j=1}^{q-1}\left(\frac{|g-a_j|}{\sqrt{1+|a_j|^2}}\right)^{\alpha_j}}{|\frac{\mathrm dg}{\mathrm dz}|}\right)^{\frac{4}{4+\epsilon}}=|h|(1+|g|^2)\left(\frac{\prod_{j=1}^q[g,a_j]^{\alpha_j}}{g^\#(z)}\right)^{\frac{4}{4+\epsilon}}.
\end{equation}
We thus follows from   (\ref{eq:curvature}) and (\ref{equ-22}) that
\begin{align*}
|K(\zeta(z))|^{1/2}&=\frac{2|\frac{\mathrm dg}{\mathrm dz}|\cdot|\frac{\mathrm dz}{\mathrm d\zeta}|}{|h|(1+|g|^2)^2}
=2g^\#(z)\cdot \left(\frac{\prod_{j=1}^q[g,a_j]^{\alpha_j}}{g^\#(z)}\right)^{\frac{4}{4+\epsilon}}\\
&=2F(z)^{1-\frac{4}{4+\epsilon}}\prod_{j=1}^q[g,a_j]^{\alpha_j}\leq 2F(z)^{\frac{\epsilon}{4+\epsilon}}
\end{align*}
Evaluating at the centre of the disk and using
(\ref{curvature-p}), we obtain 
\begin{align}\label{estimate-K}
	|K(p)|^{1/2}=|K(\zeta(0))|^{1/2}
\leq 2F(0)^{\frac{\epsilon}{4+\epsilon}}\leq
2\left(\frac{2A_0}{ RL^{27/10}}\right)^{\frac{\epsilon}{4+\epsilon}}.
\end{align}
We now  estimate the intrinsic distance $d(p)$ by 
integrating the arc-length element $\mathrm ds$ along the curve  $\Gamma_{a_0}(R)$, it follows from  (\ref{equ-22}) that 
\begin{align*}
d(p)\leq\int_{\Gamma_{a_0}(R)}\mathrm ds=\int_{L(R)}|h|(1+|g|^2)\left|\frac{\mathrm d\zeta}{\mathrm dz}\right|\cdot |\mathrm dz|
\leq\int_{L(R)} F(z)^{\frac{4}{4+\epsilon}}|\mathrm dz|
\end{align*}
Lemma \ref{lem:disk} yields
\begin{align*}
	d(p)&\leq\int_{L(R)} F(z)^{\frac{4}{4+\epsilon}}|\mathrm dz|=\int_0^R \left(\frac{A_0}{L^{\frac{27}{10}}}\cdot \frac{2R}{R^2-r^2}\right)^{\frac{4}{4+\epsilon}}\mathrm dr\\
	&\leq \left(\frac{2A_0}{L^{\frac{27}{10}}} \right)^{\frac{4}{4+\epsilon}}\int_0^R \left( \frac{1}{R-r}\right)^{\frac{4}{4+\epsilon}}\mathrm dr.
\end{align*}
Carrying out the integration yields 
$$d(p)\leq\left(\frac{2A_0}{L^{\frac{27}{10}}}\right)^{\frac{4}{4+\epsilon}}\cdot\frac{4+\epsilon}{\epsilon}R^{\frac{\epsilon}{4+\epsilon}}.$$
Combining this estimate with (\ref{estimate-K}),
we have
\begin{equation*}
|K(p)|^{1/2}d(p)\leq\frac{4A_0(4+\epsilon)}{\epsilon}\cdot \frac{1}{L^{\frac{27}{10}}}.
	\end{equation*}
This proves (\ref{eq:separated}) with
 $C(D_0)=\frac{4A_0(D_0)(4+\epsilon)}{\epsilon}$.
\end{proof}

\section{The proof of Theorem~\ref{thm:main}}\label{prof-main}
If $g$ is constant, then $K\equiv 0$ and (\ref{eq:main}) holds trivially. 
We henceforth assume that $g$ is nonconstant. Let $E=\{a_1,\ldots,a_q\}$ denote  the retained set introduced in Section \ref{sec:parameters}, and set
$$L=\min_{i<j}[a_i,a_j]$$
as its minimal half-chordal separation. 
We rotate the immersion so that one retained normal direction coincides with the north pole. 
This rotation preserves the induced metric, the local multiplicities, and all half-chordal distances. After this rotation, $\infty\in E$.
Fix a constant $0<D_0<1$, we divide the proof into  two cases.\par

\medskip
\noindent\emph{Case $1$: $0\in E$.}

\smallskip
If $0\in E$, then $[0,\infty]=1\geq D_0$, and Theorem \ref{thm:main}  follows immediately from Theorem \ref{lem:separated}.\par 
	
\medskip
\noindent\emph{Case $2$: $0\notin E$.}

\smallskip
Set
$$
\xi=\frac{1}{g},\qquad \xi_j=\frac{1}{a_j}\quad(1\leq j\leq q),
\qquad \omega_\xi=g^2\omega,
$$
with the conventions $1/\infty=0$ and $1/0=\infty$. Then all $\xi_j$ are finite.
We first verify that the immersion $X$ is invariant under this coordinate transformation. 
From (\ref{equ-XZ}), we have
\begin{align*}
	2\partial X
	&= \bigl(1-g^2,\,i(1+g^2),\,2g\bigr)\omega\\
	&= \bigl(\xi^2-1,\,i(1+\xi^2),\,2\xi\bigr)\omega_\xi.
\end{align*}
At a pole of $g$ of order $k$, $\omega$ vanishes to order $2k$, so $\omega_\xi$ extends holomorphically and is nonvanishing there. At a zero of $g$ of order $k$, $\omega_\xi$ vanishes to order $2k$, which cancels the pole of $\xi^2$. The above equality therefore holds on all of $M$. In particular,
$$
\mathrm ds=(1+|g|^2)|\omega|=(1+|\xi|^2)|\omega_\xi|,
$$
so both the Gaussian curvature $K$ and the geodesic distance $d(p)$ remain invariant.\par

\medskip
For each $j$, $\xi^{-1}(\xi_j)=g^{-1}(a_j)$, with the same multiplicity at each preimage point, since $w\mapsto 1/w$ is a biholomorphism of the Riemann sphere. Furthermore, for finite nonzero $a_i,a_j$, formula (\ref{eq:chord}) gives
$$
[\frac{1}{a_i},\frac{1}{a_j}]
=\frac{|a_i-b_j|}{\sqrt{1+|a_i|^2}\sqrt{1+|a_j|^2}}
=[a_i,a_j].
$$
By continuity, the above equality holds on the entire sphere.
Consequently, 
$$L=\min_{i<j}[\xi_i,\xi_j]=\min_{i<j}[a_i,a_j].$$
Define
$$
r=\max_{1\leq j\leq q}|\xi_j|,\qquad
R_0=\frac{D_0}{\sqrt{1-D_0^2}},
$$
and pick $a_*\in E$ such that $\xi_*=1/a_*$ satisfies $|\xi_*|=r$. The prescribed values are distinct, so $r>0$.\par

\medskip
\noindent\emph{Subcase $2.1$: $r\geq R_0$.}
If $r\geq R_0$, then
$$
[\infty,a_*]=[0,\xi_*]
=\frac{r}{\sqrt{1+r^2}}
\ge \frac{R_0}{\sqrt{1+R_0^2}}=D_0.
$$
Applying Theorem \ref{lem:separated}, we obtain from \eqref{eq:separated}
$$
|K(p)|^{1/2}\leq \frac{C}{d(p)L^{27/10}}
\le \frac{C}{d(p)L^3},
$$
where the last inequality follows from that  $0<L\leq 1$.

\medskip
\noindent\emph{Subcase $2.2$: $0<r<R_0$.}
Set $\mu=r/R_0\in(0,1)$, and
$$\widetilde g=\mu g,\quad
\widetilde a_j=\mu a_j,\quad
\widetilde E=\{\widetilde a_1,\ldots,\widetilde a_q\}.$$
It is readily verified that $\infty\in\widetilde E$ and 
$\widetilde g^{-1}(\widetilde a_j)=g^{-1}(a_j)$
with the same multiplicity. \par

\medskip
Write $\widetilde \xi_j=1/\widetilde a_j=\xi_j/\mu$.
Since $|\xi_*/\mu|=R_0$, the half-chordal diameter of
$\widetilde E$ is at least
$$
[\infty,\mu a_*]=[0,\xi_*/\mu]
=\frac{R_0}{\sqrt{1+R_0^2}}=D_0.
$$
Since $|\widetilde \xi_j|\leq R_0$ for every $j$,
$$
[\widetilde a_i,\widetilde a_j]
=\frac{|\xi_i-\xi_j|}
{\mu\sqrt{1+|\widetilde \xi_i|^2}\sqrt{1+|\widetilde \xi_j|^2}}
\geq \frac{|\xi_i-\xi_j|}{\mu(1+R_0^2)}
\geq \frac{[a_i,a_j]}{\mu(1+R_0^2)}.
$$
Furthermore,
\begin{align}\label{equ-10}
\widetilde L:=\min_{i<j}[\widetilde a_i,\widetilde a_j]
\geq \frac{L}{\mu(1+R_0^2)},\qquad
L\leq [0,\xi_*]\leq r=\mu R_0.
\end{align}

\medskip
We endow the Riemann surface $M$ with the auxiliary length element
$$\mathrm d\widetilde s=(1+\mu^2|g|^2)|\omega|.
$$
At points where $g$ is finite, $\omega$ has nonvanishing. 
Near a pole of $g$,
$$
\mathrm d\widetilde s=(\mu^2+|\xi|^2)|\omega_\xi|,
$$
where $\omega_\xi=g^2\omega$ is holomorphic and nowhere zero. 
Hence,
$\mathrm d\widetilde s$ is smooth and positive on $M$.
Since $g$ is nonconstant and $\mu<1$, this length element differs from
the one induced by $X$. 
Let $\widetilde K$ and $\widetilde d(p)$ denote  the quantities from
Theorem \ref{lem:separated} associated with $\mathrm d\widetilde s$.
By (\ref{eq:curvature}) and $\widetilde g'=\mu g'$, 
$$
\mu^2\mathrm ds\leq \mathrm d\widetilde s\leq\mathrm ds, \qquad
|\widetilde K|^{1/2}\geq\mu|K|^{1/2}.
$$
Both estimates extend continuously across the poles of $g$.
The two metrics share the same divergent curves.
Integrating the lower bound along any such curve emanating from $p$ and passing to the infimum yields
 $\widetilde d(p)\geq\mu^2 d(p)$.

\medskip
Applying Theorem \ref{lem:separated}  to $(\widetilde g,\omega,\widetilde E)$ and using (\ref{equ-10}),
we get
\begin{align*}
|K(p)|^{1/2}&\leq \frac{|\widetilde K(p)|^{1/2}}{\mu}
\leq \frac{C}{\mu\,\widetilde d(p)\,\widetilde L^{27/10}}
\leq \frac{C}{\mu^3 d(p)\,\widetilde L^{27/10}}\\
&\leq \frac{C(1+R_0^2)^{27/10}}{d(p)L^3}\left(\frac{L}{\mu}\right)^{3/10}\leq \frac{C(1+R_0^2)^{27/10}R_0^{3/10}}{d(p)L^3}.
\end{align*}
If $d(p)=\infty$,
then $\widetilde d(p)=\infty$ as well, so the estimate remains
valid with the convention $1/\infty=0$.
Since $L^{-27/10}\leq L^{-3}$ whenever $0<L\leq 1$, 
 there exists an absolute constant $C_\ast(D_0)$ such that
\begin{equation*}
	|K(p)|^{1/2}\leq \frac{C_\ast(D_0)}{d(p)L^3}\qquad(p\in M),
\end{equation*}
where 
$$
C_\ast(D_0)=C\max\bigl\{1,(1+R_0^2)^{27/10}R_0^{3/10}\bigr\}.
$$
While $C_\ast(D_0)$ depends on the fixed parameter $D_0$, $D_0$ is an auxiliary parameter that can be fixed once and for all, independently of  the prescribed values and their multiplicities. 
Accordingly, $C(D_0)$ may be taken to be an absolute constant.
This  completes the proof of Theorem \ref{thm:main}.

\section{Sharpness}\label{sharp-3}
In Example \ref{ex:enneper} the Gauss map omits an entire neighborhood of $\infty$. Is the exponent $3$ still optimal if exactly four values are omitted ? Mo and Osserman \cite{MoOsserman1990} proved that if the Gauss map of a complete nonflat minimal surface omits four values, it takes every other value infinitely often. We exhibit a family of incomplete minimal surfaces for which exactly four values are omitted and a fifth has a single preimage of multiplicity two. Even in this case, where $\gamma=4+\frac{1}{2}$, the exponent $3$ is optimal.

\begin{example}[Sharpness with four omitted values and an attained ramified value]\label{ex:attained}
For $R\geq 1$, let $\Omega=\mathbb C\setminus\{\pm1,\pm\sqrt{2},\pm\sqrt{3}\}$.
We 
consider the Weierstrass data 
on $\Omega$,
$$g_R(z)=R(z^2+1),\qquad \omega=\mathrm dz.$$
From (\ref{equ-XZ}), 
we know that 
\begin{align*}
2x_{1z}\mathrm dz&=(1-R^2(z^2+1)^2)\mathrm dz,\\
2x_{2z}\mathrm dz&=i(1+R^2(z^2+1)^2)\mathrm dz,\\
2x_{3z}\mathrm dz&=2R(z^2+1)\mathrm dz.
\end{align*}
These $(1,0)$-forms  define a single-valued minimal immersion
$X_R\colon\Omega\to\mathbb R^3$ with induced length element 
$$\mathrm ds_R=\bigl(1+R^2|z^2+1|^2\bigr)|\mathrm dz|.$$
One easily checks that $g_R$ omits  $2R,3R,4R$ and $\infty$, while the value $R$ is attained only at $z=0$ with multiplicity two, as $g_R(z)-R = Rz^2$. The prescribed set
$E_R=\{R,2R,3R,4R,\infty\}$
thus has total weight $\gamma = 4+\frac{1}{2} =\frac{9}{2}$.

\medskip
We consider the Gaussian curvature at $z=i$, where $g_R(i)=0$ and $g_R'(i)=2Ri$.
By (\ref{eq:curvature}),
\begin{equation}\label{ex-equ-1}
|K_R(i)|^{1/2}=\frac{2|g_R'(i)|}{(1+|g_R(i)|^2)^2}=4R.
\end{equation}
To obtain a lower bound for $d_R(i)$, observe that every divergent curve emanating from $i$ must cross the annulus
$\frac{1}{4}\leq |z-i|\leq\frac{1}{2}$, on which
$$|z^2+1|=|z-i||z+i|
\geq \frac{1}{4}\left(2-\frac{1}{2}\right)=\frac{3}{8}.$$
Thus $\mathrm ds_R\geq(9R^2/64)|\mathrm dz|$ along a segment of the curve with Euclidean length at least $1/4$. 
For an upper bound, 
let $z(t)=t+i(1-t)$ be  a  divergent line segment on the  interval $[0,1)$
with Euclidean length $\sqrt{2}$ and satisfying $|z|\leq1$.  
It follows that
\begin{equation}\label{ex-equ-2}
\frac{1}{4}\cdot\frac{9R^2}{64}\leq d_R(i)\leq\sqrt{2}\cdot(1+R^2(|z|^2+1)^2)=\sqrt{2}(1+4R^2).
\end{equation}
The least half-chordal distance  of  $E_R=\{R,2R,3R,4R,\infty\}$ is 
\begin{equation*}
L_R=[3R,4R]
=\frac{R}{\sqrt{1+9R^2}\sqrt{1+16R^2}}
>\frac{1}{14R}.
\end{equation*}
Combining the estimates (\ref{ex-equ-1}) and (\ref{ex-equ-2}), 
we  conclude that for every
$\eta>0$,
$$|K_R(i)|^{1/2}d_R(i)L_R^{3-\eta}\geq (\frac{1}{14})^{5-\eta}R^{\eta}\longrightarrow\infty
	\quad(R\to\infty),
$$
which shows that the exponent $3$ in Theorem \ref{thm:main} is optimal even within this class of minimal immersions.
\end{example}

\end{document}